\documentclass[11pt,letterpaper]{amsart}
                \usepackage{amsmath}
\usepackage{amsfonts}
\usepackage{amssymb}
\usepackage{amsthm}
\usepackage{url}
\usepackage[all]{xy}
\usepackage{dsfont}
\usepackage{graphicx}
\usepackage{caption}
\usepackage{subcaption}
\usepackage{comment} 
\usepackage{stmaryrd}
\usepackage{hyperref}
\usepackage{todonotes}
\usepackage{color}
\usepackage{enumerate,tikz-cd}
\usepackage{fixltx2e}
\usepackage{MnSymbol}
\usepackage{comment}
\allowdisplaybreaks

\numberwithin{equation}{section}

\newtheorem{proposition}{Proposition}[section]

\newtheorem{lemma}[proposition]{Lemma}
\newtheorem{theorem}[proposition]{Theorem}
\newtheorem{corollary}[proposition]{Corollary}

\theoremstyle{definition}
\newtheorem{remark}[proposition]{Remark}
\newtheorem{definition}[proposition]{Definition}
\newtheorem{example}[proposition]{Example}

\DeclareMathOperator{\Bl}{Bl}

\DeclareMathOperator{\ord}{ord}

\DeclareMathOperator{\Amp}{Amp}
\DeclareMathOperator{\NS}{NS}
\DeclareMathOperator{\Eff}{Eff}
\DeclareMathOperator{\supp}{supp}
\DeclareMathOperator{\Ent}{Ent}

\newcommand{\N}{\mathbb{N}}
\newcommand{\R}{\mathbb{R}}
\newcommand{\C}{\mathbb{C}}

\newcommand{\Z}{\mathbb{Z}}

\newcommand{\Q}{\mathbb{Q}}

\newcommand{\pr}{\mathbb{P}}

\renewcommand{\phi}{\varphi}

\newcommand\MA{\mathrm{MA}}

\newcommand\vol{\mathrm{vol}}

\title[K-stability of crepant resolutions of Fano varieties]{K-stability of crepant resolutions of Fano varieties}

\author[Elena Denisova]{Elena Denisova}

\author[Ruadha\'i Dervan]{Ruadha\'i Dervan}

\address{Ruadha\'i Dervan, Warwick Mathematics Institute, Zeeman Building, University of Warwick, United Kingdom}\email{ruadhai.dervan@warwick.ac.uk}

\address{Elena Denisova, School of Mathematics \& Statistics, University of Glasgow, United Kingdom}\email{Elena.Denisova@glasgow.ac.uk}

\begin{document}

\begin{abstract} 
We prove uniform K-stability of crepant resolutions of uniformly K-stable Fano varieties, with respect to polarisations which give the exceptional divisor small volume. Our result provides explicit uniformly K-stable polarisations, in contrast with corresponding  analytic results. As such, we obtain the first explicit examples of smooth polarised varieties admitting constant scalar curvature K\"ahler metrics through the recent general resolution of the Yau--Tian--Donaldson conjecture. Our results hold  for more general morphisms with non-positive discrepancies, and also apply to the Calabi--Yau and general type settings.
\end{abstract}

\maketitle

\section{Introduction}

The notion of uniform K-stability of a smooth polarised variety $(X,L)$, so that $X$ is projective and $L$ is ample, is now known to be equivalent to the existence of a unique constant scalar curvature K\"ahler (cscK) metric in $c_1(L)$, establishing the Yau--Tian--Donaldson conjecture \cite{DZ, AT, BJ, CL3}. Uniform K-stability, however, remains a rather mysterious condition, and its algebro-geometric meaning is opaque. Due to this, while we now have a solution of the Yau--Tian--Donaldson conjecture for arbitrary polarised varieties, this recent work has not produced any  explicit new examples of smooth polarised varieties admitting cscK metrics (inexplicit, deformation-theoretic examples are known to exist \cite{RDgeneral}). 

The most important special case of the Yau--Tian--Donaldson conjecture is when $X$ is a Fano variety and $L=-K_X$ is its anticanonical class \cite{CDS}. Here, the theory has been remarkably successful, and we have an increasingly complete understanding of which Fano varieties admit K\"ahler--Einstein metrics \cite{calabi-book,xu-book}. In particular, there are a great many examples of K\"ahler--Einstein Fano manifolds whose existence follows only from uniform K-stability. The reason the Fano theory is more tractable is that uniform K-stability can be understood through divisorial valuations in this case, and ideas from birational geometry can be imported to create a working theory \cite{KFvaluative, CL}. 

Motivated by the corresponding Fano theory, a more general valuative theory of uniform K-stability has been introduced, which characterises uniform K-stability through finite collections of divisorial valuations, packaged into what are called divisorial measures \cite{DL, BJ23, CL2, BJ, MPWN}. In contrast with the Fano case, one can no longer expect that divisorial valuations individually capture uniform K-stability, and finite collections are essential to the more general theory. The motivation for building this theory was to produce a more practical and explicit theory of uniform K-stability, modelled on the success of the Fano case.

Our goal here is to produce the first setting in which these new valuative tools can be used to produce examples of uniformly K-stable varieties, inaccessible with prior techniques. As a consequence, the examples thus produced are the first explicit examples of smooth polarised varieties admitting cscK metrics, where this existence only follows from the recent resolution of the Yau--Tian--Donaldson conjecture. The scope of our results is rather small, and we believe the value in our results is primarily as a proof-of-concept, both for the aforementioned valuative tools, and for the Yau--Tian--Donaldson conjecture itself. 

Before stating our main result, we give an example. Consider a singular cubic surface $X\subset \pr^3$ with a single $A_1$-singularity. Such examples exist, with three-dimensional moduli. Blowing up the singular point produces a crepant resolution $\pi: Y \to X$, and denoting by $E'$ the exceptional divisor, the $\R$-line bundle $-K_Y - \epsilon E' = \pi^*(-K_X)-\epsilon E'$ is ample provided $0<\epsilon<1$. Our result implies that $(Y,-K_Y - \epsilon E')$ is uniformly K-stable, hence admits cscK metrics, within the range $0<\epsilon<\frac{1}{4}$. 

The existence of cscK metrics on $Y$ for $0<\epsilon\ll 1$ follows from work of Arezzo--Pacard \cite{AP}, since $X$ itself admits an orbifold K\"ahler--Einstein metric \cite{BW}. The Arezzo--Pacard work uses gluing techniques, and as such provides no control over the range of $\epsilon$ for which cscK metrics are obtained. There have since been generalisations due to Boucksom--Jonsson--Trusiani \cite{BJT}, who use different techniques from pluripotential theory, but whose work also does not provide explicit bounds in the parameter $\epsilon$. While our result is applicable in a substantially  narrower range than their work, our work provides stronger, explicit bounds when it does actually apply.

We now state our general result. Let $(X,-K_X)$ be a uniformly K-stable Fano variety, and let $\pi: Y \to X$ be a birational morphism from a normal projective variety. We assume that the discrepancies of $\pi$ are non-positive, so if we write $K_Y - \pi^*K_X = -E,$ then $E$ is effective. We let $E'$ denote an arbitrary effective $\Q$-divisor with $-E'$ being $\pi$-ample; such an $E'$ exists as $\pi$ is projective. As such, $L_{\epsilon} = -\pi^*K_X - \epsilon E'$ is ample for sufficiently small $\epsilon$, which is explicit in examples; we restrict to $\epsilon$ in this ample range. We assume  $E$ and $E'$ are sums of prime $\Q$-Cartier divisors; this is automatic if $Y$ is smooth (or even $\Q$-factorial). Uniform K-stability of $(X,-K_X)$ is measured through its delta invariant $\delta(X) \in \R_{>0}$ \cite{FO, BlumJonsson20}, where $(X,-K_X)$ being uniformly K-stable is equivalent to $\delta(X)>1$. Our statement also employs the dimension $n=\dim X$ and the volume $\vol(L_{\epsilon})$.

\begin{theorem}\label{thm:intromainthm}
With these hypotheses, $(Y,L_{\epsilon})$ is uniformly K-stable for $0<\epsilon \ll 1$. More precisely, uniform K-stability holds provided $$\delta(X) \frac{\vol(L_{\epsilon})}{\vol(-K_X)}-1>\frac{n+1}{\vol(-K_X)}\nabla_{E+\epsilon E'}\vol(L_{\epsilon}).$$
\end{theorem}

In the statement, $\nabla_H \vol(L) = nL^{n-1}\cdot H$ denotes the derivative of the volume. As $\epsilon\to 0$, the left-hand side tends to a strictly positive constant, while the right-hand side tends to zero. We have not tried to optimise the sufficient condition stated, and for example, a sharper version  involving in addition the alpha invariant of $X$ holds, which is the version used in our cubic surface example. It is a challenging problem to understand precisely the range of $\epsilon$ for which uniform K-stability holds, and our techniques provide only a sufficient condition.

The philosophy of our result is that, while $Y$ is not Fano, it is nevertheless ``close'' to Fano. As such, our motivation is that techniques that apply to the Fano case itself may help in understanding the uniform K-stability of $Y$. We use two main existing ideas involved in the Fano theory, which have largely inspired our work. Firstly, we use an idea of Fujita (who proved openness of uniform K-stability in the ample cone of a Fano variety, near $-K_X$) \cite{KFopen}, which motivates us to consider  the log Fano pair $(Y,E+\epsilon E';L_{\epsilon})$; our hypotheses ensure this is log Fano. Secondly, we use work of Trusiani \cite{Trusiani23}, which allows us to prove uniform K-stability of this pair by a monotonicity result in $\epsilon$. 

Quantitatively estimating the difference between uniform K-stability of $(Y,L_{\epsilon})$ itself and $(Y,E+\epsilon E';L_{\epsilon})$ is the main technical novelty of our work, and does not follow from existing ideas. Here, we use the non-Archimedean Calabi--Yau theorem \cite{BJglobal} to transfer a question around divisorial measures to one involving valuative data (another way of packaging divisorial valuations together), where ultimately the quantity we must bound is a restricted volume analogue of quantities which have previously appeared; once we have obtained its explicit expression, we bound it reasonably directly. 

Our results extend also to the Calabi--Yau and general type cases, where the results are much simpler (see Theorems \ref{CY} and \ref{GT}), and to the case of log pairs, in an identical manner which we omit. 

Given the increasing understanding of the relationship between complex analytic and complex algebraic geometry, it would be na\"ive to claim that Theorem \ref{thm:intromainthm} cannot be proven using purely analytic means. That said, our work does lie entirely within algebraic geometry, and many of our techniques (notably going into Proposition \ref{Sdifferencebound}, which is the key new technical result) use deep algebro-geometric machinery. As such, at the very least it would require  new ideas to give a truly analytic approach to our work. 

We also note that our hypothesis that $(X,-K_X)$ be uniformly K-stable forces the automorphism group of $X$ to be finite \cite{BX}. That this is necessary in general is visible even in the simplest example of projective space, which admits a K\"ahler--Einstein metric (and is hence K-polystable and reduced uniformly K-polystable) but whose blowup $\Bl_p\pr^2$ is K-unstable with respect to any polarisation. Through analytic means, with an inexplicit range of $\epsilon$, a complete characterisation of when one-point blowups admit cscK metrics has been given by Sz\'ekelyhidi, the second author and Sektnan when $X$ is smooth \cite{GS, DS}. This characterisation is through stability of the point blown up in the sense of geometric invariant theory, and builds on algebro-geometric work of Stoppa \cite{JS}. Analogous partial results hold for higher-dimensional blowups \cite{SS}, but no complete general characterisation is known. It would be interesting to extend our work to the case when $X$ admits continuous automorphisms. We also note the remarkable recent work of Sj\"ostr\"om Dyrefelt, who proves that an arbitrary smooth polarised variety can be blown up in such a way that the blowup admits a cscK metric \cite{ZSD}.

We end by recalling the history of examples of cscK metrics produced by instances of the Yau--Tian--Donaldson conjecture; while our examples are the first using the recent, general solution of this conjecture, there have been many prior instances in special cases where the Yau--Tian--Donaldson conjecture had already been proven. The first such instance was the toric surface case, due to Donaldson \cite{SKD}, where K-polystable examples were provided by Wang--Zhou \cite{wang-zhou-toric}. In the absence of large symmetry, the second author provided the first K-stable examples which at the time were not known to admit cscK metrics \cite{RDalpha}; the existence of such metrics was proven later as a consequence of the work of Chen--Cheng \cite{RDmabuchi,CC}. As mentioned above, in the Fano case there have been a great many examples, beginning with Ilten--S\"u{\ss} \cite{IS}.


\subsection*{Acknowledgements} The second author thanks R\'emi Reboulet for many helpful discussions on related problems; much of our work is motivated by \cite{DervanReboulet26}. ED was funded by an EPSRC Doctoral Prize Fellowship at the University of Glasgow. RD was funded by a Royal Society University Research Fellowship (URF/R1/20104). 

\subsection*{AI Declaration} ED used AI tools for discussion of mathematical ideas while preparing the paper. We also asked an LLM for a referee report on a completed draft of the paper, and made the corresponding changes, which included some sign errors and various typos.

\section{Preliminaries}

\subsection{Positivity and singularities}We recall some classical notions of positivity and singularity of projective varieties, and more generally log pairs. The  material covered is standard, and may be found in \cite{RL1,RL2, KM, BFJ}.

\subsubsection{Positivity and volume of line bundles}  Consider a normal projective variety $X$ of dimension $n$, and let $L$ be a line bundle. 

\begin{definition}
 The \emph{volume} of $L$ is the limit $$\vol(L)=\lim_{k\to\infty}\frac{h^0(X,kL)}{k^n/n!},$$ and we say that $L$ is \emph{big} if its volume is positive. 
\end{definition}

The volume extends by homogeneity to $\Q$-line bundles, and by continuity to $\R$-line bundles. It vanishes identically on the complement of the big cone, and as numerically equivalent line bundles have equal volume, it thus defines a function $$\vol: \NS_{\R}(X)\to \R.$$ Thus defined, $\vol$ is continuously differentiable on the big cone of $X$, but may fail to be differentiable on its closure. When $L$ is actually ample, or even nef, its volume is the intersection number $L^n$. The volume is a birational invariant under pullback, so to compute it, one can always pass to a smooth birational model of $X$.

For $L \in \NS_{\R}(X)$ to be big is equivalent to the existence of an ample $A$ and an effective $E$ lying in $\NS_{\R}(X)$ such that $L=A+E$. The volume can be computed from such decompositions of $L$, provided one passes to birational models. Indeed, by a result of Fujita $$\vol(L) = \sup_{\pi^*L = A+E}\vol(A),$$ where $\pi: Y \to X$ is a birational morphism, and $A$ and $E$ are ample and effective on $Y$ respectively. 

The result of Fujita motivates the positive intersection product of Boucksom--Favre--Jonsson \cite{BFJ}. Denoting by $\Eff^1(X)\subset \NS_{\R}(X)$ the effective cone of $X$, its closure $\overline{\Eff^1(X)}$ is the pseudoeffective cone, whose interior in turn is the big cone. We use the notation $N_{n-p}(X)_{\R}$ for the vector space of numerical equivalence classes of $(n-p)$-cycles on $X$, and let $\Eff_{n-p}(X) \subset N_{n-p}(X)_{\R}$ denote the cone of effective $n-p$-cycles. 

For $p\in\N_{>0}$, the positive intersection product produces a map $$\left(\overline{\Eff^1(X)}\right)^p \to N_{n-p}(X)_{\R},$$ defined for $L_1,\ldots,L_p$ big by $$\langle L_1\cdot\ldots\cdot L_p\rangle = \sup_{D_1,\ldots,D_p, \pi} \pi_*((\pi^*L_1-D_1)\cdot \ldots \cdot (\pi^*L_p-D_p)),$$ where $\pi: Y \to X$ is a birational morphism, $D_1,\ldots, D_p \in \overline{\Eff_{n-1}(Y)}$ are such that $\pi^*L_i-D_i$ is nef for each $i$, and where we say that  two cycles $C_1, C_2\in N_{n-p}(X)_{\R}$ satisfy $$C_1\geq C_2$$ if $C_1-C_2\in \overline{\Eff_{n-p}(X)}$; we will use this notation consistently for inequalities of cycles or line bundles. When $L_1,\ldots,L_p\in\overline{\Eff_{n-1}(X)}$, we fix an ample line bundle $A$ on $X$ and define $$\langle L_1\cdot\ldots\cdot L_p\rangle = \lim_{\epsilon\to 0^*}\langle L_1+\epsilon A\cdot\ldots\cdot L_p+\epsilon A\rangle;$$ the limit exists independently of choice of $A$. We define the positive intersection product to be zero when one of the inputs lies in the complement of $\overline{\Eff^1(X)} \subset \NS_{\R}(X)$.

A basic property of the positive intersection product we use is that it is monotonic in effective directions, so if $L,L' \in \overline{\Eff^1(X)},$ then for all $p$ $$\langle L+L'\rangle^{n-p} \geq \langle L\rangle^{n-p}.$$

When $p=n$ we obtain a zero-cycle, and the degree identifies $N_0(X)_{\R} \cong \R$. It is then a basic part of the theory that $$\vol(L) = \langle L\rangle^n,$$ where the right-hand side denotes the positive intersection product of $L$ with itself $n$-times.

\subsubsection{Differentiability of volume} Given that the volume is differentiable on the big cone, it is natural to ask for an explicit expression for its derivative. For $D \in \NS_{\R}(X)$, we can intersect a numerical cycle class $\alpha$ with it, and we denote the resulting cycle by $\alpha\cdot D \in N_{n-p-1}(X)_{\R}$.

\begin{theorem}
For a big ($\R$-)line bundle $L\in \NS_{\R}(X)$, the derivative of the volume in the direction $D\in \NS_{\R}(X)$ is given by $$\frac{d}{dt}\bigg |_{t=0} \vol(L+tD) = n\langle L\rangle^{n-1}\cdot D.$$
\end{theorem}

The derivative of volume also admits an expression in terms of sections, whenever this makes sense. Thus supposing  $D$ is actually an effective prime divisor in $X$ and $L$ is integral,  we may consider the \emph{restricted volume} $$\vol_{X|D}(L):=\lim\limits_{k\to\infty}\frac{\dim \mathrm{Im} (H^0(X,kL)\to H^0(D,kL|_D))}{k^{(n-1)}/(n-1)!}.$$ We then have \cite[Theorem B]{BFJ} \cite{LM}, for $L$ big
$$\frac{d}{dt}\bigg |_{t=0} \vol(L+tD) = n\vol_{X|D}(L),$$ so in particular the positive intersection product computes the restricted volume.

We use the following property of the positive intersection product in our arguments, which uses the restricted-volume interpretation of the derivative of the volume function. Suppose $\pi: Y \to X$ is a birational morphism, $L$ is a  line bundle on $X$ and $Q$ is an effective, exceptional $\Q$-divisor on $Y$. Then it is a standard consequence of the projection formula that, provided $Q$ is in addition integral, we have $$H^0(Y,\pi^*L) = H^0(Y,\pi^*L+Q),$$ and in particular $\langle \pi^*L\rangle^{n-1}\cdot Q = 0$. We require a generalisation.

\begin{proposition}\label{prop:refined-proj}
Let $\pi: Y \to X$ be a birational morphism from a normal projective variety, $L$ a line bundle on $X$, $Q$ an effective exceptional $\Q$-Cartier divisor on $Y$ and $F$ an effective $\R$-Cartier divisor on $Y$. Suppose $Q$ and $F$ have no common components, and that $\pi^*L-F$ is big. Then $$\langle \pi^*L-F\rangle^{n-1}\cdot Q = 0.$$ 
\end{proposition}

\begin{proof} We prove that, assuming $F$ and $Q$ are integral,  under the same hypotheses $$H^0(Y,\pi^*L-F+Q) = H^0(Y,\pi^*L-F).$$ Applying this to various scalings, and using continuity, then implies for all $t\geq 0$ $$\langle \pi^*L-F+tQ\rangle^n = \langle \pi^*L-F\rangle^n,$$ and so by differentiability of volume $$\langle \pi^*L-F\rangle^{n-1}\cdot Q = 0.$$ Note linearity  in $Q$ is what allows us to assume $Q$ is integral. 

To prove the claimed equality of global sections, note that the subspace $$H^0(Y,\pi^*L-F) \subset H^0(Y,\pi^*L)$$ consists of global sections of $\pi^*L$ vanishing along $F$, and that we may canonically identify $H^0(Y,\pi^*L+tQ) = H^0(Y,\pi^*L)$. Since $Q$ and $F$ have no common components, the subspace $$H^0(Y,\pi^*L-F+Q) \subset H^0(Y,\pi^*L+Q)$$ also  consists of  global sections of $\pi^*L$ which vanish along $F$, via our identification $H^0(Y,\pi^*L+tQ) = H^0(Y,\pi^*L)$. The result follows.  \end{proof}

We require another, basic  property of the positive intersection product. For $D$ an effective prime divisor on $X$, we say that $L' \in \overline{\Eff^1(X)}$ is \emph{$D$-pseudoeffective} if $L'$ lies in the closure of the cone of $[E] \in \NS_{\R}(X)$ such that there is an effective  representative $E \in [E]$ such that $D \not\subseteq \supp E$. Thus the condition asks that the components of $E$ and $D$ are distinct, and the assumptions imply $[E]$ restricts to a pseudoeffective  $\R$-line bundle on $D$.

\begin{lemma}\label{lem:d-psef}
If $L'$ is $D$-pseudoeffective, then $$\langle L+L'\rangle^{n-1}\cdot D \geq \langle L\rangle^{n-1}\cdot D.$$
\end{lemma}

If $D$ is in addition nef, this result is an obvious consequence of monotonicity of the positive intersection product. In general, one argues using the restricted volume and by continuity properties.

\subsection{Divisorial valuations and singularities} Beyond the volume, we will be interested in other measures of positivity, namely pseudoeffective thresholds and expected vanishing orders, and a measure of singularities, through log discrepancy. Both of these in fact are defined for divisorial valuations on $X$. 

\begin{definition} A \emph{prime divisor over} $X$ is an integral Cartier divisor $F\subset Y \to X$, where $\pi: Y \to X$ is a birational projective morphism with $Y$ normal. A \emph{divisorial valuation} on $X$ is a valuation of the form $a\ord_F$ for $a\in \Q_{\geq 0}$, where $F$ is a prime divisor over $X$.
\end{definition}

In particular, rational functions are identified on $X$ and $Y$ through $\pi$, and so a divisorial valuation induces a valuation on the function field $K(X)$ in the usual manner. The variety $Y$ with $F\subset Y$ can further be taken to be smooth, and on occasion we assume this is so without making this explicit.

Let $L$ be a big $\R$-line bundle on $X$.

\begin{definition}
The \emph{pseudoeffective threshold} $\tau_L(v)$ of a nontrivial divisorial valuation $v=a\ord_F$ is $$\tau_L(v) = \max\left\{\lambda\in \R_{>0}: \pi^*L-\lambda a^{-1}F\in \overline{\Eff^1(Y)}\right\},$$ where $F\subset Y$ is a prime divisor. 
\end{definition}

Since the big cone is the interior of the pseudoeffective cone, $\tau_L(v)$ can also be computed as a supremum over $t$ such that the corresponding line bundle is big. When $v$ is a nontrivial divisorial valuation, its pseudoeffective threshold is necessarily finite. 

Another approach to measuring the interaction between $L$ and $v$ is through the vanishing of sections along $v$.

\begin{definition}\cite{KFvaluative}
We define the \emph{expected vanishing order} of $L$ along $v=c\ord_F$ to be $$S_L(v) = \frac{1}{\vol(L)}\int_0^{\infty}\vol(\pi^*L-\lambda c^{-1} F) d\lambda.$$
\end{definition}

Note that the integrand vanishes once $\lambda>\tau_L(v)$ definitionally, so one could replace the integral with an integral to $\tau_L(v)$. We use the following bounds between $\tau_L(v)$ and $S_L(v)$. 

\begin{lemma}\label{psef-to-s-bounds}\cite[Section 2.5]{BlumJonsson20}
For a divisorial valuation $v$ we have $$\frac{1}{n+1}\tau_L(v)\le S_L(v)\le \tau_L(v).$$ If $L$ is further ample, then $S_L(v)\le \frac{n}{n+1}\tau_L(v)$.
\end{lemma}

Our measure of singularities also involves birational models. To make the following definition, we assume that $X$ is normal and $\Delta$ is an effective $\R$-Weil divisor such that $K_X+\Delta$ is $\R$-Cartier; under these assumptions we say that $(X,\Delta)$ is a \emph{pair}. Let $\pi: Y \to X$ be a birational morphism with $Y$ normal, projective and $\Q$-Gorenstein. 

\begin{definition} For a prime divisor $F$ over $X$ lying on $Y$, we define the \emph{log discrepancy} of $(X,\Delta)$ along $F$ to be $$A_{(X,\Delta)}(F)=1+\ord_F(K_Y-\pi^*(K_X+\Delta)),$$ where we employ the convention of \cite[Notation 2.26]{KM}. For $v$ a divisorial valuation of the form $a\ord_F$, we define $$A_{(X,\Delta)}(v) = aA_{(X,\Delta)}(F).$$
\end{definition}

Log discrepancies allow us to measure singularities, in the following sense.

\begin{definition}
We say that $(X,\Delta)$ is \emph{klt} (or has \emph{klt singularities}) if for all nontrivial divisorial valuations $v$ on $X$ we have $$A_{(X,\Delta)}(v)>0.$$
\end{definition}

We also say that $(X,\Delta)$ is a \emph{klt pair}. A basic property is that positivity of log discrepancies can be checked for divisorial valuations lying on an arbitrary log resolution of $(X,\Delta).$

\subsection{Uniform K-stability} We fix a klt pair $(X,\Delta)$, and let $L$ be an ample $\R$-line bundle on $X$.

\subsubsection{Numerical invariants and uniform K-stability} We first define uniform K-stability in the log Fano setting. The following invariants, which are key to this definition, incorporate all divisorial valuations on $X$ in a nontrivial manner.

\begin{definition}\label{def:uniform-k-stability-fano}\cite{BlumJonsson20} We define the {\it alpha invariant} of $X$ to be 
$$\alpha(X,\Delta;L)=\inf_{v}\frac{A_{(X,\Delta)}(v)}{\tau_L(v)},$$
and define the {\it delta invariant} of $X$ to be 
$$\delta(X,\Delta;L)=\inf_{v}\frac{A_{(X,\Delta)}(v)}{S_L(v)},$$
where the infimum is taken over all nontrivial divisorial valuations on $X$. 
\end{definition}

Homogeneity implies that these quantities may be computed using prime divisors over $X$. Lemma \ref{psef-to-s-bounds} then implies that for $L$ ample \begin{equation} \frac{n+1}{n}\alpha(X,\Delta;L)\le \delta(X,\Delta;L)\le (n+1)\alpha(X,\Delta;L).\end{equation}

The delta invariant is most important when $X$ is \emph{log Fano}, which means that $-(K_X+\Delta) = L$ is ample. 

\begin{definition}\label{fanodef} Suppose $(X,\Delta)$ is a log Fano klt pair. Then we say that $(X,\Delta)$ is \emph{uniformly K-stable} if $\delta(X,\Delta)>1.$

\end{definition}

\begin{remark}
Uniform K-stability of $(X,\Delta)$ is equivalent to it being \emph{K-stable}, which asks that $A_{(X,\Delta)}(E) - S_{-(K_X+\Delta)}(E)>0$ for all nontrivial prime divisors $E$ over $X$, by a famous result of Liu--Xu--Zhuang \cite{LXZ}. Uniform K-stability plays the more prominent role in our work. The equivalence of the definition we have given here with the classical approach is established in \cite{KFvaluative, CL}.
\end{remark}

\subsubsection{Uniform K-stability in general} In order to define uniform K-stability for $(X,\Delta;L)$ outside the log Fano case, we must consider more general objects than divisorial valuations. We assume that $(X,\Delta)$ is a klt pair and that $L$ is an ample $\R$-line bundle. The approach we take follows \cite{DervanReboulet26, RW}, which build on \cite{CL2, BJ, MPWN}, and in particular we avoid the more classical definition involving test configurations.

\begin{definition} We say that a finite collection $\{v_i,t_i\}$ defines \emph{valuative data} if each $v_i$ is a distinct  divisorial valuation on $X$ and $t_i \in \R$.\end{definition}

For valuative data $\{v_i=a_i\ord_{F_i},t_i\}$, by standard properties of divisorial valuations we may assume that each $F_i$ lies on a  single birational model $\pi:Y \to X$ of $X$. Without loss of generality, we further assume that the $t_i$ are ordered such that $t_0 \leq t_1 \leq\ldots$.

\begin{definition}
We define the \emph{$S$-invariant} of valuative data $\{v_i=a_i\ord_{F_i},t_i\}$ to be $$S_L(\{v_i,t_i\}) = t_0 + \frac{1}{L^n}\int_{t_0}^{\infty}\vol\left(L - \sum_i \frac{\max\{\lambda - t_i, 0\}}{a_i}F_i\right)d\lambda.$$
\end{definition}

We use two main properties of this invariant. Firstly, it satisfies the translation property \begin{equation}\label{eq:trans-S}S_L(\{v_i,t_i+c\}) = S_L(\{v_i,t_i\}) + c,\end{equation} where our notation $\{v_i,t_i+c\}$ means that we add $c$ to each element $t_i \in\R$. The second is the following:

\begin{proposition}\label{prop:differentiating-S}\cite[Proposition 4.13]{DervanReboulet26} For fixed valuative data $\{v_i,t_i\}$, the function $L\to S_L(\{v_i,t_i\})$ is differentiable, with derivative  given for $H\in \NS_{\R}(X)$ by

\begin{multline*}
  \nabla_H S_L(\{v_i,t_i\}) =  \frac{n}{\langle L\rangle^n}\int_{t_0}^{\infty}\Big\langle L - \sum_i \frac{\max\{\lambda - t_i, 0\}}{a_i}F_i \Big\rangle^{n-1}\cdot H d \lambda  \\
   -\frac{n\cdot \langle L\rangle^{n-1}\cdot H}{(\langle L\rangle^n)^2} \int_{t_0}^{\infty}\Big\langle L - \sum_i \frac{\max\{\lambda - t_i, 0\}}{a_i}F_i \Big\rangle^{n} d \lambda.
\end{multline*}
\end{proposition} 

We next involve the log discrepancy, with respect to a collection of numbers $\xi_i$ which we extract from $S_L(\{v_i,t_i\})$. Define $$\xi_j = \frac{\partial S_L(\{v_i,t_i\})}{\partial t_j},$$ following Reboulet--Wu.

\begin{theorem}\label{lem:explicit-xi}\cite[Theorem 4.1]{RW}
The $\xi_j$ are nonnegative, and sum to one.
\end{theorem}

\begin{proof}
The integral defining $S_L(\{v_i,t_i\})$ is a sum over $i$ of integrals from $\lambda$ between $t_i$ and $t_{i+1}$; on each of these finite regions, it is clear that the integrand is differentiable. When approaching the boundary of the big cone, where the volume may fail to be differentiable, one argues as in \cite[Proposition 4.13]{DervanReboulet26} and \cite[Theorem 2.18]{BJ23} to obtain differentiability under the integral sign. We thus obtain $$\xi_j = \frac{n}{a_j L^n}\int_{t_j}^{\infty} \left\langle  L - \sum_i \frac{\max\{\lambda - t_i, 0\}}{a_i}F_i\right\rangle^{n-1}\cdot F_j  d \lambda,$$ proving nonnegativity.

The translation property $$S_L(\{v_i,t_i+c\}) = S_L(\{v_i,t_i\}) + c$$ and the chain rule then imply, given directional differentiability, that $\sum_i \xi_i = 1$.
\end{proof}

We are now in a position to define uniform K-stability more generally. 
\begin{definition} We define the  \emph{Mabuchi functional} $M$ on valuative data $\{v_i,t_i\}$ by $$M(\{v_i,t_i\}) = \sum_i \xi_i A_{(X,\Delta)}(v_i) + \nabla_{K_X+\Delta} S_L(\{v_i,t_i\}),$$ and the \emph{norm} of $\{v_i,t_i\}$ to be $$\|(\{v_i,t_i\})\| = \nabla_LS_L(\{v_i,t_i\}).$$ We say that $(X,\Delta; L)$ is \emph{uniformly K-stable} if there exists an $\eta>0$ such that for all valuative data $(\{v_i,t_i\})$ we have $$M(\{v_i,t_i\})\geq \eta \|(\{v_i,t_i\})\|.$$
\end{definition}

\begin{remark}
When $(X,\Delta)$ is log Fano with $L=-(K_X+\Delta)$, uniform K-stability in this sense is equivalent to the notion given in Definition \ref{fanodef}, as will be explained further in Example \ref{ex:fanocygt}.  In general, the equivalence of the definition we present here  and the usual definition \cite{RDuniform, BHJ} is a combination of work of Trusiani \cite{AT} and also \cite{DL, BJ23, CL2, BJ, MPWN, DervanReboulet26, RW}.
\end{remark}

\subsection{Divisorial stability} We give another approach to uniform K-stability, which is known as divisorial stability. Rather than valuative data, the objects we associate numerical invariants to from this perspective are \emph{divisorial measures} \cite{BJ23}; our approach follows \cite{DervanReboulet26, RW}. We consider as before a log pair $(X,\Delta)$ and an ample $\R$-line bundle $L$.

\begin{definition} A \emph{divisorial measure} is a finite collection $\mu = \{v_i,\xi_i\}$ where $v_i$ are distinct divisorial valuations on $X$, $\xi_i\geq 0$ and $\sum_i \xi_i = 1.$\end{definition}

Although the precise sense in which divisorial measures actually induce measures is largely irrelevant to us (that being on the Berkovich analytification of $X$), we retain the corresponding notation. In particular, we may integrate a function on the space of divisorial valuations on $X$ against a divisorial measure $\mu$, so if $f$ is such a function then $$\int f d\mu = \sum_i \xi_i f(v_i).$$

\begin{definition} We define the \emph{entropy} of a divisorial measure to be 
$$\Ent_{(X,\Delta)}(\mu)=\int A_{(X,\Delta)}d\mu,$$ so that explicitly $\Ent(\mu) = \sum_i \xi_i A_{(X,\Delta)}(v_i).$
\end{definition}

The other key invariant associated to a divisorial measure is its norm.

\begin{definition} We define the \emph{norm} of a divisorial measure $\mu = \{v_i,\xi_i\}$ to be $$\|\mu\|_L = \sup_{t\in \R^{|I|}}\{ S_L(t) - \langle \xi, t\rangle\}.$$\end{definition}

Much as with the norm of valuative data, a crucial property is differentiability of the norm.

\begin{proposition}\cite{BJ23, RW}
For a fixed divisorial measure $\mu$, the function $\Amp_{\R}(X) \to \R$ defined by $L \to \|\mu\|_L$ is differentiable in $L$.
\end{proposition}

It follows from Theorem \ref{lem:explicit-xi} that given valuative data $\{v_i,t_i\}$, there is a canonical way in which to obtain an associated divisorial measure, and we denote $$\MA(\{v_i,t_i\})= \{v_i,\xi_i\}.$$ In the reverse direction, the non-Archimedean Calabi--Yau theorem provides the following: 

\begin{theorem}\label{thm:CY}\cite{BJglobal}
Given a divisorial measure $\{v_i,\xi_i\}$, up to translation there is unique valuative data $\{v_i,t_i\}$ with $$\MA(\{v_i,t_i\}) = \{v_i,\xi_i\}.$$
\end{theorem}

Here, uniqueness means modulo the addition of a constant, namely modulo $\{v_i,t_i\} \to \{v_i,t_i+c\}$ for $c\in \R$ independent of $i$. 

The result is due to Boucksom--Jonsson, and a more direct approach is given in \cite{DWN,DervanReboulet26, RW}. A key point of this result is that there is a $t\in \R^{|I|}$ satisfying $$\|\mu\|_L  = S_L(t) - \langle \xi, t\rangle,$$ which is precisely the $t$ such that $\MA(\{v_i,t_i\}) = \{v_i,\xi_i\}$. In the proof of this result, the following convexity property is a key component.

\begin{proposition}\label{measure-concavity}
Fix divisorial valuations $v_i$ and an ample line bundle $L$. Then for $\Delta \subset \R^{|I|}$ consisting of $\{\xi_i\}$ with $\xi_i\geq 0$ and $\sum_i \xi_i=1$, the operator $\Delta \to \R$ taking $\{\xi_i\}$ to $\|\{v_i,\xi_i\}\|_L$ is convex. 
\end{proposition}

Given the correspondence between divisorial measures and divisorial data, it is  natural to interpret uniform K-stability in terms of divisorial measures. We have now introduced each of the numerical invariants necessary in order to explain this interpretation.

\begin{definition} For a divisorial measure $\mu=\{v_i,\xi_i\}$, we define its \emph{beta invariant} to be $$\beta_{(X,\Delta; L)}(\mu)= \sum_i \xi_i A_{(X,\Delta)}(v_i) + \nabla_{K_X+\Delta} \|\mu\|_L.$$ We then say that $(X,\Delta;L)$ is \emph{divisorially stable} if there exists an $\eta>0$ such that for all divisorial measures $\mu$ we have $$\beta_{(X,\Delta; L)}(\mu) \geq \eta \|\mu\|_L.$$  
\end{definition}

To relate divisorial stability and uniform K-stability, the main ingredient is the following, which may be found in various levels of generality in \cite{BJ23, DervanReboulet26, RW}.

\begin{proposition}\label{prop:differentiating}
For valuative data $\{v_i,t_i\}$  with $\MA(\{v_i,t_i\}) = \mu$, we have equality of norms $$\|\mu\|_L = \|\{v_i,t_i\}\|_L$$ and further for $H\in \NS_{\R}(X)$ $$\nabla_H \|\mu\|_L = \nabla_H S_L(\{v_i,t_i\}).$$  In addition, the homogeneity property $$\nabla_L \|\mu\|_L = \|\mu\|_L$$ holds.\end{proposition}

Note that this result implies nonnegativity of the norm, from the corresponding result for valuative data, which follows from the explicit expression provided by Proposition \ref{prop:differentiating-S}. From this, the following is a simple consequence of equality of the norms involved, along with the non-Archimedean Calabi--Yau theorem.

\begin{corollary}
Uniform K-stability of $(X,\Delta;L)$ is equivalent to divisorial stability of $(X,\Delta;L)$.
\end{corollary}

\begin{example}\label{ex:fanocygt}\cite{BJ23}
The theory simplifies for three basic classes of projective varieties.
\begin{enumerate}[(i)]
\item When $(X,\Delta)$ is Fano with $L=-(K_X+\Delta)$, then divisorial stability is equivalent to $\delta(X,\Delta)>1$. Indeed, this is a consequence of homogeneity of the norm, which implies $$\beta(\mu)= \sum_i \xi_i A_{(X,\Delta)}(v_i) - \|\mu\|_{L},$$ along with the convexity property of Proposition \ref{measure-concavity}.
\item When $(X,\Delta)$ is Calabi--Yau in the sense that $K_X+\Delta$ is numerically trivial, then $\beta(\mu) = \sum_i\xi_iA_{(X,\Delta)}(v_i)$ and divisorial stability is automatic as we assume $(X,\Delta)$ has klt singularities.
\item When $L=K_X+\Delta$ is ample, so that $(X,\Delta)$ is a log canonical model, by homogeneity we reduce to $$\beta(\mu)= \sum_i \xi_i A_{(X,\Delta)}(v_i) + \|\mu\|_{L},$$ and divisorial stability is automatic provided $(X,\Delta)$ has log canonical singularities, which definitionally asks that $A_{(X,\Delta)}(v_i)\geq 0$ for all $v_i$.
\end{enumerate}
\end{example}

\section{Main result}
We next turn to proving our main theorem, whose setup is as follows. We fix a uniformly K-stable Fano variety $X$, and let $\pi: Y \to X$ be a birational morphism with non-positive discrepancies, with $Y$ a normal projective variety with $\Q$-Gorenstein singularities. This condition asks, if we write $$K_Y - \pi^*K_X = -E,$$ for $E$ to be effective. Our main motivating example is when $E$ is actually trivial and $Y$ is smooth, so that $Y$ is a crepant resolution of $X$. If the birational morphism $\pi$ is nontrivial, its existence forces $X$ to be singular.

We endow $Y$ with a family of ample line bundles. By projectivity of $\pi$, there exists an effective $\R$-divisor $E'$ on $Y$ such that  $-E'$ is $\pi$-ample. We do not require $E'$ to be $\pi$-exceptional, so such an $E'$ exists automatically as $\pi$ is projective. We take an arbitrary such divisor and  set $$L_{\epsilon} = \pi^*(-K_X) - \epsilon E';$$ this is ample for $0<\epsilon \ll 1$, and we assume throughout that $\epsilon$ is chosen such that this holds. We assume that $E$ and $E'$ are sums of prime $\Q$-Cartier divisors, as is automatic if $Y$ is smooth or $\Q$-factorial. We denote by $V_{\epsilon} = \vol(L_{\epsilon})$, and set in addition $V_0 =\vol(-K_X)$.

\begin{theorem}\label{thm:bodymainthm} The polarised variety $(Y,L_{\epsilon})$ is uniformly K-stable for all $0<\epsilon\ll 1$ sufficiently small. More precisely, uniform K-stability holds provided $L_{\epsilon}$ is ample and 
$$ \left(\delta(X) \frac{V_{\epsilon}}{V_0}-1 \right)-\frac{\nabla_{E+\epsilon E'}V_{\epsilon}}{V_{0}}\frac{\delta(X)}{\alpha(X)}>0. $$
\end{theorem}

\subsection{A monotonicity result} We begin by recalling a monotonicity result due to Trusiani \cite{Trusiani23}; the condition that $X$ is Fano plays no role. The result applies to a single divisorial valuation $v$ on $X$; we denote $v=a\ord_F$ where $F\subset Z$ lies on a birational model $Z$ of $X$. As $X$ and $Y$ are birational, $v$ also defines a divisorial valuation on $Y$, and we may assume that $Z$ has compatible morphisms to both $Y$ and $X$. It will be convenient to denote by $\phi_{E'}$ the function on divisorial valuations defined by $$\phi_{E'}(v) = v(E'),$$ so $\phi_{E'}(v)=a\ord_F(E')$; note in particular that $\phi_{E'}(v)\geq 0$. We are interested in relating valuative invariants on $(X,-K_X)$ and $(Y,L_{\epsilon})$. The following result of Trusiani, which allows us to do so, was proven analytically; we give an analogous algebro-geometric proof.

\begin{proposition}\cite[Proposition 5.7]{Trusiani23}\label{S+measure-monotonicity}
The function $$\epsilon \to V_{\epsilon}(S_{L_{\epsilon}}(v) + \epsilon \phi_{E'}(v))$$ is decreasing in $\epsilon$.
\end{proposition}

\begin{proof} Since all quantities are differentiable, we differentiate in $\epsilon$. Set $$V_{\epsilon}' = \frac{d}{d\epsilon} V_{\epsilon} = -nL_{\epsilon}^{n-1}\cdot E',$$ which is non-positive.  We then note that $$\frac{d}{d\epsilon} S_{L_{\epsilon}}(v) = -\nabla_{E'}S_{L_{\epsilon}}(v),$$ and a special case of Proposition \ref{prop:differentiating-S} gives

\begin{align*}\nabla_{E'}S_{L_{\epsilon}}(v) &= \frac{n}{V_{\epsilon}}\int_0^{\infty}\left\langle L_{\epsilon}-\frac{\lambda}{a}  F\right\rangle^{n-1}\cdot E' d \lambda
  -n\frac{L_{\epsilon}^{n-1}\cdot E'}{V_{\epsilon}^2} \int_0^{\infty}\vol\left(L_{\epsilon}-\frac{\lambda}{a}  F\right) d \lambda, \\ &= \frac{n}{V_{\epsilon}}\int_0^{\infty}\left\langle L_{\epsilon}-\frac{\lambda}{a}  F\right\rangle^{n-1}\cdot E' d \lambda+
  \frac{V_{\epsilon}'}{V_{\epsilon}} S_{L_{\epsilon}}(v).\end{align*}

We may thus calculate explicitly \begin{align*}&\frac{d}{d\epsilon}\left(V_{\epsilon}(S_{L_{\epsilon}}(v) + \epsilon \phi_{E'}(v))\right)
\\ &= V'_{\epsilon}(S_{L_{\epsilon}}(v)+ \epsilon \phi_{E'}(v))+V_{\epsilon}(-\nabla_{E'}S_{L_{\epsilon}}(v)+\phi_{E'}(v)), \\ &=V'_{\epsilon}(S_{L_{\epsilon}}(v)+ \epsilon \phi_{E'}(v))-n\int_0^{\infty}\left\langle L_{\epsilon}-\frac{\lambda}{a}  F\right\rangle^{n-1}\cdot E' d \lambda-
  V_{\epsilon}'S_{L_{\epsilon}}(v) + V_{\epsilon}\phi_{E'}(v), \\ &=\epsilon V'_{\epsilon}\phi_{E'}(v)+V_{\epsilon}\phi_{E'}(v)-n\int_0^{\infty}\left\langle L_{\epsilon}-\frac{\lambda}{a}  F\right\rangle^{n-1}\cdot E' d \lambda.\end{align*}

Justifying differentiating under the integral sign as in \cite[Theorem 2.18]{BJ23}, much as in \cite[Proposition 3.9]{DL} we note \begin{align*}\int_0^{\infty}\left\langle L_{\epsilon}- \frac{\lambda}{a}  F\right\rangle^{n-1}\cdot F d \lambda &= - \frac{a}{n}\int_0^{\infty} \frac{d}{d \lambda}  \left\langle L_{\epsilon}-\frac{\lambda}{a}  F\right\rangle^{n} d \lambda, \\ &= \frac{a}{n}V_{\epsilon},\end{align*} by the fundamental theorem of calculus. This implies that $$V_{\epsilon}\phi_{E'}(v) = n\int_0^{\infty}\left\langle L_{\epsilon}- \frac{\lambda}{a}  F\right\rangle^{n-1}\cdot \left(\frac{\phi_{E'}(v)}{a}F\right) d \lambda;$$ in particular \begin{align*}&\frac{d}{d\epsilon}\left(V_{\epsilon}(S_{L_{\epsilon}}(v) + \epsilon \phi_{E'}(v))\right)
 = \epsilon V'_{\epsilon}\phi_{E'}(v)+n\int_0^{\infty}\left\langle L_{\epsilon}- \frac{\lambda}{a}  F\right\rangle^{n-1}\cdot \left(\frac{\phi_{E'}(v)}{a}F - E'\right) d \lambda.\end{align*} By definition $\phi_{E'}(v) = a\ord_F(E')$, so $-(\frac{\phi_{E'}(v)}{a}F - E')$ is effective. As such, both terms are non-positive (as $\phi_{E'}(v)\geq 0)$ and so  $$\frac{d}{d\epsilon}\left(V_{\epsilon}(S_{L_{\epsilon}}(v) + \epsilon \phi_{E'}(v))\right) \leq 0.$$\end{proof}

We use the following consequence.

\begin{corollary}\label{trusiani-cor}
For all $\epsilon>0$ we have $$S_{-K_X}(v) \geq \frac{V_{\epsilon}}{V_0}(S_{L_{\epsilon}}(v) + \epsilon \phi_{E'}(v)).$$
\end{corollary}

\subsection{The corresponding pair} The main advantage of our hypothesis that $X$ is Fano is that we can employ the monotonicity result, Proposition  \ref{S+measure-monotonicity}, to control the uniform K-stability of an associated log Fano pair. This is motivated by the work of Fujita, who proved openness of uniform K-stability within the ample cone of a fixed Fano variety, around its anticanonical class \cite{KFopen}. We consider the effective $\R$-divisor $ E+\epsilon E'$ on $Y$. 

\begin{lemma}\label{lemma:klt} The pair $(Y, E+\epsilon E')$ is log Fano.\end{lemma}

\begin{proof}
By definition $L_{\epsilon} = \pi^*(-K_X) - \epsilon E'$ and $K_Y = \pi^*K_X  -E$, so \begin{align*}-(K_Y + ( E+\epsilon E')) &=-(\pi^*K_X - E +(E +\epsilon E')),\\ &= -(\pi^*K_X+\epsilon E'), \\ &= L_{\epsilon},\end{align*} proving that $(Y,E+\epsilon E')$ is log Fano since $L_{\epsilon}$ is ample by hypothesis.
\end{proof}

The goal of the present section is to prove the following bound, which implies that the log Fano pair $(Y, E+\epsilon E')$ is uniformly K-stable.

\begin{proposition} \label{betapairbound} Suppose $\delta(X) \geq \frac{V_0}{V_{\epsilon}}.$ Then we have a lower bound $$\beta_{(Y, E+\epsilon E'; L_{\epsilon})}(\mu) \geq  \left(\delta(X) \frac{V_{\epsilon}}{V_0}-1\right)\left(\|\mu\|_{L_{\epsilon}} + \epsilon \int \phi_{E'}d\mu\right).$$ In particular $$\beta_{(Y, E+\epsilon E'; L_{\epsilon})}(\mu) \geq  \left(\delta(X) \frac{V_{\epsilon}}{V_0}-1\right)\|\mu\|_{L_{\epsilon}}.$$
\end{proposition}

\begin{proof}
For an arbitrary divisorial valuation $v$ we have a lower bound \begin{align*}A_X(v) &\geq \delta(X) S_{-K_X}(v), \\ &\geq \delta(X)\frac{V_{\epsilon}}{V_0}(S_{L_{\epsilon}}(v) + \epsilon \phi_{E'}(v)),\end{align*} where the second inequality follows from Proposition \ref{S+measure-monotonicity}.

Fix a divisorial measure $\mu =\{v_i, \xi_i\}$. Since $$\sum_i \xi_iA_X(v_i) \geq \sum_i\xi_i  \delta(X)S_{-K_X}(v_i),$$ by what we have proven \begin{equation}\label{eq:sofar}\sum_i\xi_i A_X(v_i) \geq \delta(X)\frac{V_{\epsilon}}{V_0}\sum_i\xi_i(S_{L_{\epsilon}}(v_i) + \epsilon \phi_{E'}(v_i)).\end{equation} 

By the log Fano condition, from Example \ref{ex:fanocygt} the quantity we must control is $$\beta_{(Y, E+\epsilon E'; L_{\epsilon})}(\mu)= \int A_{(Y, E+\epsilon E')} d\mu - \|\mu\|_{L_{\epsilon}},$$ where we note $$A_{(Y, E+\epsilon E')}(v_i) = A_X(v_i) -\epsilon \phi_{E'}(v_i)$$ by definition. Convexity of the norm, namely Proposition \ref{measure-concavity}, gives $$\sum_i \xi_iS_{L_{\epsilon}}(v_i) \geq \|\mu\|_{L_{\epsilon}},$$ and hence \begin{align*} \beta_{(Y, E+\epsilon E'; L_{\epsilon})}(\mu) &= \sum_i \xi_i A_{(Y, E+\epsilon E')}(v_i) -  \|\mu\|_{L_{\epsilon}}, \\ &= \sum_i \xi_i (A_X(v_i) - \epsilon\phi_{E'}(v_i)) -  \|\mu\|_{L_{\epsilon}}, \\ &\geq  \sum_i \xi_i (A_X(v_i) - \epsilon\phi_{E'}(v_i) -  S_{L_{\epsilon}}(v_i)).\end{align*} 

We next use Equation \eqref{eq:sofar} to obtain

\begin{align*}\beta_{(Y, E+\epsilon E'; L_{\epsilon})}(\mu)  &\geq  \left(\delta(X) \frac{V_{\epsilon}}{V_0}-1\right)\left(\sum_i \xi_i(S_{L_{\epsilon}}(v_i) + \epsilon \phi_{E'}(v_i))\right), \\ &\geq \left(\delta(X) \frac{V_{\epsilon}}{V_0}-1\right)\left(\|\mu\|_{L_{\epsilon}} + \epsilon \int \phi_{E'}d\mu\right),\end{align*} where we again use convexity of the norm. \end{proof}

The following helps motivate the setup, but is not directly used.

\begin{corollary}\label{cor:klt}
Provided $\delta(X)> \frac{V_0}{V_{\epsilon}}$, the log Fano pair $(Y, E+\epsilon E'; L_{\epsilon})$ is uniformly K-stable, and in particular is klt. 
\end{corollary}

The only content in this corollary is that the pair must be klt, which follows by Odaka and Odaka--Sun \cite{YO, OS}.  The precise form in which we will use Proposition \ref{betapairbound} is as follows.

\begin{corollary}\label{cor:used-cor} Assume $\delta(X)> \frac{V_0}{V_{\epsilon}}.$ Then we have an upper bound on the entropy of the form $$\int A_X d\mu \leq \frac{\delta(X)\frac{V_{\epsilon}}{V_0}}{\delta(X)\frac{V_{\epsilon}}{V_0} - 1}\beta_{(Y,E+\epsilon E';L_{\epsilon})}(\mu).$$
\end{corollary}

\begin{proof}
By homogeneity, exactly as in Proposition \ref{betapairbound} $$\beta_{(Y,E+\epsilon E';L_{\epsilon})}(\mu) = \int A_Xd\mu - \epsilon\int \phi_{E'}d\mu - \|\mu\|_{L_{\epsilon}},$$ so rearranging $$\int A_Xd\mu =  \beta_{(Y,E+\epsilon E';L_{\epsilon})}(\mu) +  \epsilon\int \phi_{E'}d\mu + \|\mu\|_{L_{\epsilon}},$$ But Proposition \ref{betapairbound} provides the bound $$\beta_{(Y, E+\epsilon E'; L_{\epsilon})}(\mu) \geq  \left(\delta(X) \frac{V_{\epsilon}}{V_0}-1\right)\left(\|\mu\|_{L_{\epsilon}} +\epsilon \int \phi_{E'}d\mu\right),$$ so $$\int A_Xd\mu \leq   \beta_{(Y,E+\epsilon E';L_{\epsilon})}(\mu)\left(1 + \frac{1}{\delta(X) \frac{V_{\epsilon}}{V_0}-1}\right),$$ which proves the result.  \end{proof}

We next relate the stability of $(Y, E+\epsilon E'; L_{\epsilon})$  to that of $(Y,L_{\epsilon})$ itself.

\begin{lemma} \label{difference}
For a divisorial measure $\mu$ $$\beta_{(Y,L_{\epsilon})}(\mu) - \beta_{(Y, E+\epsilon E'; L_{\epsilon})}(\mu) = -\left(\nabla_{ E+\epsilon E'}\|\mu\|_{L_{\epsilon}} - \int \phi_{ E+\epsilon E'}d\mu\right).$$
\end{lemma}

\begin{proof}
This is a consequence of the definitions of the objects involved. Firstly, we recall  
$$\beta_{(Y,L_{\epsilon})}(\mu) = \sum_i \xi_i A_Y(v_i) - \nabla_{-K_Y}\|\mu\|_{L_{\epsilon}},$$ while 
\begin{align*}\beta_{(Y, E+\epsilon E'; L_{\epsilon})}(\mu) &= \sum_i \xi_i A_{(Y, E+\epsilon E')}(v_i) - \|\mu\|_{L_{\epsilon}}, \\ &= \sum_i \xi_i (A_Y(v_i) - \phi_{E}(v_i) - \epsilon \phi_{E'}(v_i)) - \|\mu\|_{L_{\epsilon}}.\end{align*} 

The homogeneity explained in Proposition \ref{prop:differentiating} implies \begin{align*}\nabla_{-K_Y}\|\mu\|_{L_{\epsilon}} &= \nabla_{-K_Y-( E+\epsilon E')}\|\mu\|_{L_{\epsilon}} + \nabla_{ E+\epsilon E'}\|\mu\|_{L_{\epsilon}}, \\ &= \|\mu\|_{L_{\epsilon}} + \nabla_{ E+\epsilon E'}\|\mu\|_{L_{\epsilon}},\end{align*} 
which allows us to prove the claim:
\begin{align*}
   \beta_{(Y,L_{\epsilon})}(\mu)- \beta_{(Y, E+\epsilon E'; L_{\epsilon})}(\mu) &=\left(\sum_i \xi_i A_Y(v_i)-(\|\mu\|_{L_{\epsilon}} + \nabla_{ E+\epsilon E'}\|\mu\|_{L_{\epsilon}})\right) \\ &- \left(\sum_i \xi_i (A_Y(v_i) - \phi_{E}(v_i) - \epsilon \phi_{E'}(v_i)) - \|\mu\|_{L_{\epsilon}}\right), \\ &=\sum_i \xi_i(\phi_{E}(v_i)+\epsilon \phi_{E'}(v_i))-\nabla_{ E+\epsilon E'}\|\mu\|_{L_{\epsilon}}, \\ &=-\left(\nabla_{ E+\epsilon E'}\|\mu\|_{L_{\epsilon}} - \int \phi_{ E+\epsilon E'}d\mu\right).\end{align*}\end{proof}

\subsection{Bounding expected vanishing and its restricted counterpart}

For an effective $\Q$-Cartier divisor $Q$ on $Y$, we next give a detailed description of the quantity \begin{equation}\label{eq:restricted}\nabla_{Q}\|\mu\|_{L_{\epsilon}} - \int \phi_{Q}d\mu\end{equation} appearing in Lemma \ref{difference}. In our application we take $Q= E+\epsilon E'$, which thus controls the difference of the relevant beta invariants. By linearity of the quantity of interest in $Q$, without loss of generality we assume $Q$ is a prime divisor, since we assume  $E$ and $E'$ are sums of prime $\Q$-Cartier divisors.

The divisorial measure $\mu = \{v_i,\xi_i\}$ is fixed in our discussion, and in addition we fix a birational model $q: Z\to Y$ such that the $F_i$ with $v_i=a_i\ord_{F_i}$ correspond to prime divisors on $Z$. We denote by $q^*Q$ and $\widetilde Q = q_*^{-1}Q$ the total and proper transforms of $Q$ respectively. The two are related by $$q^*Q = \widetilde Q + \sum_j \ord_{E_j}(Q)E_j,$$ where $E_j$ are a finite collection of $q$-exceptional prime divisors. We may thus write  \begin{equation}\label{eq:prop-vs-total-G}q^*Q =G +  \sum_j \frac{v_j(Q)}{a_j}F_j,\end{equation} where the support of $G$, which need not be prime, does not contain any of the $F_j$. The proper transform $\widetilde Q$ is thus either one of the $F_j$, or is a component of $G$. If $\widetilde Q = F_j$, we then set $t_Q = t_j$ for the relevant $j$, and we otherwise set $t_Q = \infty$. 

Our aim is to understand the quantity of Equation \eqref{eq:restricted} through valuative data, as opposed to measures. Fix valuative data $\{v_i,t_i\}$ satisfying $$\MA(\{v_i,t_i\}) = \{v_i,\xi_i\},$$ which exists through the non-Archimedean Calabi--Yau theorem, namely Theorem \ref{thm:CY}. The relevant quantity will be the following ``restricted volume'' analogue of $S_{L_{\epsilon}}(t)$: $$S_{L_{\epsilon}|\widetilde Q}(t) = t_0 +  \frac{n}{\nabla_QV_{\epsilon}}\int_{t_0}^{t_Q}\left\langle L_{\epsilon} - \sum_i \frac{\max\{\lambda-t_i,0\}}{a_i}F_i\right\rangle^{n-1}\cdot \widetilde Qd\lambda,$$  where we note $$\nabla_QV_{\epsilon} = \nabla_Q(\vol(L_{\epsilon}))=nL_{\epsilon}^{n-1}\cdot Q.$$ In addition note that \begin{equation}\label{eq:rest-trans} S_{L_{\epsilon}|\widetilde Q}(t+c) = S_{L_{\epsilon}|\widetilde Q}(t) + c.\end{equation}  We next explain how to relate this to its measure-theoretic counterpart. 

 \begin{proposition} \label{Sdifferencebound}We have 
 $$\nabla_{Q}\|\mu\|_{L_{\epsilon}} - \int \phi_{Q}d\mu = -\frac{\nabla_QV_{\epsilon}}{V_{\epsilon}}\Big(S_{L_{\epsilon}}(t)- S_{L_{\epsilon}|\widetilde Q}(t)\Big).$$ 

\end{proposition}

\begin{proof} The translation properties of Equations \eqref{eq:trans-S} and \eqref{eq:rest-trans} imply we may assume $t_0=0$.  We abbreviate $$L_{\epsilon}(\lambda,t) = L_{\epsilon}-\sum_i \frac{\max \{\lambda-t_i,0\}}{a_i}F_i,$$ in order to ease exposition.  The quantity $ \nabla_Q||\mu||_{L_{\epsilon}}$ may be calculated through valuative data by Proposition \ref{prop:differentiating} as

\begin{align*} 
& \nabla_Q||\mu||_{L_{\epsilon}}= \frac{n}{ V_{\epsilon}}\int_0^{\infty}\left\langle 
    L_{\epsilon}(\lambda,t)\right\rangle^{n-1} \cdot q^*Q d\lambda-\frac{\nabla_QV_{\epsilon}}{V_{\epsilon}}S_{L_{\epsilon}}(t).\end{align*}

From Theorem \ref{lem:explicit-xi}, the relationship between the $\xi_j$ and the $t_j$ is  \begin{align*}\xi_j &= \frac{\partial S_{L_{\epsilon}}(\{v_j,t_j\})}{\partial t_j}, \\ &= \frac{n}{a_j V_{\epsilon}}\int_{t_j}^{\infty} \left\langle L_{\epsilon}(\lambda,t)\right\rangle^{n-1}\cdot F_j  d \lambda; \end{align*} note that this integral is from $t_j$ to $\infty$. As in Equation \eqref{eq:prop-vs-total-G}, we  write $$q^*Q = G +  \sum_j \frac{v_j(Q)}{a_j}F_j.$$

We turn to the term $\int \phi_Q d\mu$, which is explicitly given by \begin{align*}\int \phi_{Q}d\mu&= \sum_{j} \xi_j \phi_{Q}(v_j), \\ &= \sum_{j} \xi_j v_j(Q).\end{align*} As such \begin{align*}& \nabla_{Q}\|\mu\|_{L_{\epsilon}} - \int \phi_{Q}d\mu \\ &= \frac{n}{V_{\epsilon}}\int_0^{\infty}\left\langle L_{\epsilon}(\lambda,t)\right\rangle^{n-1} \cdot G d\lambda  +\frac{n}{ V_{\epsilon}}\sum_j \frac{v_j(Q)}{a_j}\int_0^{t_j}\left\langle 
    L_{\epsilon}(\lambda,t)\right\rangle^{n-1} \cdot F_j d\lambda - \frac{\nabla_QV_{\epsilon}}{V_{\epsilon}}S_{L_{\epsilon}}(t).\end{align*}

To prove the proposition,  by definition of $S_{L_{\epsilon}|\widetilde Q}(t)$ it thus suffices to prove that \begin{align*}\int_0^{\infty}\left\langle L_{\epsilon}(\lambda,t)\right\rangle^{n-1} \cdot G d\lambda + \sum_{j} \frac{v_j(Q)}{a_j}\int_0^{t_j}\left\langle 
    L_{\epsilon}(\lambda,t)\right\rangle^{n-1} \cdot F_j d\lambda = \int_0^{t_Q}\left\langle L_{\epsilon}(\lambda, t)\right\rangle^{n-1}\cdot \widetilde Qd\lambda,\end{align*} where we recall that $t_Q$ is defined to either equal $t_j$ if  $\widetilde Q = F_j$, and otherwise is given by $t_Q = \infty$. 

There are two cases to consider. We firstly consider the case when there is no $j$ such that $F_j=\widetilde Q$, so that $t_Q = \infty$. In this case we may write $$G = \widetilde Q + G',$$ where $G'$ is $q$-exceptional. Note in addition that, definitionally, the support of $G'$ does not contain any of the $F_j$. As such, Proposition \ref{prop:refined-proj} applies to give $$\int_0^{\infty} \left\langle L_{\epsilon}(\lambda,t)\right\rangle^{n-1} \cdot G' d\lambda = 0.$$ To conclude, note that since we integrate over the region $0\leq \lambda \leq t_j$ $$\int_0^{t_j}\left\langle 
    L_{\epsilon}(\lambda,t)\right\rangle^{n-1} \cdot F_j d\lambda = \int_0^{t_j}\left\langle 
    L_{\epsilon}-\sum_{i=0}^{j-1} \frac{\max \{\lambda-t_i,0\}}{a_i}F_i\right\rangle^{n-1} \cdot F_j d\lambda.$$ If $\ord_{F_j(Q)}\neq 0$, then $F_j$ must be $q$-exceptional, since no $F_j$ can equal $\tilde Q$ itself. Since the integrand involves a positive intersection product with $F_j$ against a term involving only $F_i$ for $i\neq j$, Proposition \ref{prop:refined-proj} again applies to prove this term vanishes. As such, we have proven the desired result when  there is no $j$ such that $F_j=\widetilde Q$.

    It thus remains to consider the case when $\widetilde Q = F_j$ for some $j$, in which case $t_Q=t_j$. We first note that $$\int_0^{\infty}\left\langle L_{\epsilon}(\lambda,t)\right\rangle^{n-1} \cdot G d\lambda = 0$$ by Proposition \ref{prop:refined-proj},  since in this case $G$ is $q$-exceptional and the support of $G$ does not contain any of the $F_i$ by construction. We in addition note that  $$v_m(Q)\int_0^{t_m}\left\langle 
    L_{\epsilon}(\lambda,t)\right\rangle^{n-1} \cdot F_m d\lambda = 0$$ for $m\neq j$, since as before if $\ord_{F_m}(Q)\neq 0$, then provided $\widetilde Q \neq F_m$,   $F_m$ must be $q$-exceptional and  Proposition \ref{prop:refined-proj} again applies. The only term remaining is therefore $$\frac{n}{V_{\epsilon}}\frac{a_j\ord_{F_j}(Q)}{a_j} \int_0^{t_Q} \left\langle 
    L_{\epsilon}(\lambda,t)\right\rangle^{n-1} \cdot F_j d\lambda = \frac{n}{V_{\epsilon}} \int_0^{t_Q} \left\langle 
    L_{\epsilon}(\lambda,t)\right\rangle^{n-1} \cdot \tilde Q d\lambda,$$ proving the result also in this case.   \end{proof}

Our next task is to bound this term, through its valuative data interpretation. The following produces such a bound, in terms of the entropy of $\mu$.

\begin{proposition}\label{S-difference-lowerbound} The $S$-invariant and its restricted analogue satisfy
$$S_{L_{\epsilon}}(t) - S_{L_{\epsilon}|\widetilde Q}(t)   \geq -\frac{\int A_X d\mu}{\alpha(X)}.$$ In particular  $$-\left(\nabla_{Q}\|\mu\|_{L_{\epsilon}} - \int \phi_{Q}d\mu\right) \geq -\frac{\nabla_QV_{\epsilon}}{V_{\epsilon}}\frac{\int A_X d\mu}{\alpha(X)}.$$ 
\end{proposition}

We begin with the following preliminary lemma.

\begin{lemma}\label{Lepthreshold} Let $F$ be a prime divisor over $Y$. Then 
$$\tau_{L_{\epsilon}}(F)\le  \frac{A_X(F)}{\alpha(X)}.$$
\end{lemma}
\begin{proof}
By definition 
$$\alpha(X)=\inf_F\frac{A_X(F)}{\tau_{-K_X}(F)},$$ so $$\tau_{-K_X}(F)\le \frac{A_X(F)}{\alpha(X,-K_X)}.$$ But since trivially $$\tau_{L_{\epsilon}}(F) \leq \tau_{\pi^*(-K_X)}(F) = \tau_{-K_X}(F)$$ as $-(L_{\epsilon} - \pi^*(-K_X)) = \epsilon E'$ is effective, the result follows.  \end{proof}

We may now prove Proposition  \ref{S-difference-lowerbound}. The proof gives a coarse bound using monotonicity of positive intersection products, using a technique we learned from \cite[Lemma 1.2]{FO}.

\begin{proof}[Proof of Proposition \ref{S-difference-lowerbound}] For the same reason as in Proposition \ref{Sdifferencebound}, we may assume $t_0=0$, and hence $$S_{L_{\epsilon}|\widetilde Q}(t) =  \frac{n}{\nabla_QV_{\epsilon}}\int_{0}^{t_Q}\left\langle L_{\epsilon} - \sum_i \frac{\max\{\lambda-t_i,0\}}{a_i}F_i\right\rangle^{n-1}\cdot \widetilde Qd\lambda.$$ On the interval when $\lambda<t_Q$, by definition of $t_Q$ and the same argument as Proposition \ref{Sdifferencebound}, the divisor $\sum_i \frac{\max\{\lambda-t_i,0\}}{a_i}F_i$ is effective and $$\widetilde Q \not\subset\supp \sum_i \frac{\max\{\lambda-t_i,0\}}{a_i}F_i,$$ so $\sum_i \frac{\max\{\lambda-t_i,0\}}{a_i}F_i$ is $\widetilde Q$-pseudoeffective. As such Lemma \ref{lem:d-psef} provides \begin{equation}\label{eq:technical-bound}\left\langle L_{\epsilon} - \sum_i \frac{\max\{\lambda-t_i,0\}}{a_i}F_i\right\rangle^{n-1}\cdot \widetilde Q \leq L_{\epsilon}^{n-1}\cdot Q.\end{equation}

Denote by $\lambda_{\max}$ the maximal value for which $L_{\epsilon} - \sum_i \frac{\max\{\lambda-t_i,0\}}{a_i}F_i$ remains within the pseudoeffective cone. We then obtain from Equation \eqref{eq:technical-bound} the coarse bound $$S_{L_{\epsilon}|\widetilde Q}(t) \leq \lambda_{\max},$$ as in the simpler situation of Fujita--Odaka \cite[Lemma 1.2]{FO}.
    
    To relate this to more geometric quantities, note the upper bound 
\begin{equation}\label{eq:psef-max}\lambda_{\max}\le t_i+\tau_{L_{\epsilon}}(v_i),\end{equation} which holds for all $i$. We also note by construction of $t$ $$S_{L_{\epsilon}}(t) - \langle \xi,t\rangle = \|\mu\|_{L_{\epsilon}},$$ so  $$S_{L_{\epsilon}}(t) \geq \langle \xi,t\rangle.$$ Thus using Equation \eqref{eq:psef-max} \begin{align*}S_{L_{\epsilon}}(t) - S_{L_{\epsilon}|\widetilde Q}(t) &\geq \langle \xi,t\rangle - \lambda_{\max}, \\ &= \sum_i \xi_i(t_i - \lambda_{\max}), \\ &\geq -  \sum_i \xi_i\tau_{L_{\epsilon}}(v_i).\end{align*} But since Lemma \ref{Lepthreshold} provides $$\tau_{L_{\epsilon}}(F)\le  \frac{A_X(F)}{\alpha(X)},$$ we see $$S_{L_{\epsilon}}(t) - S_{L_{\epsilon}|\widetilde Q}(t) \geq -\sum_i \xi_i \frac{A_X(v_i)}{\alpha(X)},$$ which implies the first part of the result. 

The consequence for $\nabla_{Q}\|\mu\|_{L_{\epsilon}} - \int \phi_{Q}d\mu$ follows from Proposition \ref{Sdifferencebound}, using that $\nabla_QV_{\epsilon}\geq 0$ as $Q$ is effective.\end{proof}

Combining Proposition \ref{S-difference-lowerbound} and Corollary \ref{cor:used-cor} (which provides an upper bound on the log discrepancy), we obtain:

\begin{corollary}\label{final-used-cor}
Assume $\delta(X)> \frac{V_0}{V_{\epsilon}}$. Then we have a lower bound $$-\left(\nabla_{Q}\|\mu\|_{L_{\epsilon}} - \int \phi_{Q}d\mu\right) \geq -\frac{\nabla_QV_{\epsilon}}{V_0}\frac{\delta(X)}{\alpha(X)}\frac{\beta_{Y,E+\epsilon E';L_{\epsilon}}(\mu)}{\delta(X)\frac{V_{\epsilon}}{V_0}-1}.$$ 
\end{corollary}

\subsection{Completing the proof} We now have all of the ingredients necessary to prove Theorem \ref{thm:bodymainthm}. We first prove the precise bound, namely divisorial stability provided $$\left(\delta(X) \frac{V_{\epsilon}}{V_0}-1 \right)-\frac{\nabla_{E+\epsilon E'}V_{\epsilon}}{V_{0}}\frac{\delta(X)}{\alpha(X)}>0,$$ and subsequently explain why this is automatic for $0<\epsilon \ll 1$. Recall we must prove that there exists an $\eta>0$ such that, for all divisorial measures $\mu$, we have $\beta_{L_{\epsilon}}(\mu)\geq \eta \|\mu\|_{L_{\epsilon}}.$

\begin{proof}[Proof of Theorem \ref{thm:bodymainthm}] This is by now a simple consequence of what we have already proven. Fix an arbitrary divisorial measure $\mu$. We consider the associated log Fano pair $(Y,E+\epsilon E'; L_{\epsilon})$, where stability of the pair $(Y,E+\epsilon E'; L_{\epsilon})$ is related to that of $(Y,L_{\epsilon})$ itself through Lemma \ref{difference}, which gives $$\beta_{(Y,L_{\epsilon})}(\mu) - \beta_{(Y, E+\epsilon E'; L_{\epsilon})}(\mu) = -\left(\nabla_{ E+\epsilon E'}\|\mu\|_{L_{\epsilon}} - \int \phi_{ E+\epsilon E'}d\mu\right).$$ 

Corollary \ref{final-used-cor} applied to $E+\epsilon E'$ gives $$-\left(\nabla_{E+\epsilon E'}\|\mu\|_{L_{\epsilon}} - \int \phi_{E+\epsilon E'}d\mu\right) \geq -\frac{\nabla_{E+\epsilon E'}V_{\epsilon}}{V_{0}}\frac{\delta(X)}{\alpha(X)}\frac{\beta_{Y,E+\epsilon E';L_{\epsilon}}(\mu)}{\delta(X)\frac{V_{\epsilon}}{V_0}-1}.$$ Here we note that the hypothesis of Theorem \ref{thm:bodymainthm} implies $\delta(X)>\frac{V_0}{V_{\epsilon}}$, since $\nabla_{E+\epsilon E'}V_{\epsilon}\geq 0$, so Corollary \ref{final-used-cor} applies. As such $$\beta_{(Y,L_{\epsilon})}(\mu) \geq \left(1-\frac{\nabla_{E+\epsilon E'}V_{\epsilon}}{V_{0}}\frac{\delta(X)}{\alpha(X)(\delta(X)\frac{V_{\epsilon}}{V_0}-1)}\right)\beta_{Y,E+\epsilon E';L_{\epsilon}}(\mu).$$ Applying Proposition \ref{betapairbound} once more to obtain $$\beta_{(Y, E+\epsilon E'; L_{\epsilon})}(\mu) \geq  \left(\delta(X) \frac{V_{\epsilon}}{V_0}-1\right)\|\mu\|_{L_{\epsilon}},$$ and rearranging coefficients, proves the claimed lower bound on $\beta_{(Y,L_{\epsilon})}(\mu)$.

In particular, this proves the theorem, provided we can in addition prove that the induced coefficient of $||\mu||_{L_{\epsilon}}$ is strictly positive for $\epsilon$ sufficiently small. To establish this, note that $V_{\epsilon} \to V_0$ as $\epsilon\to 0$, while $\delta(X)>1$ by assumption. As such, it suffices to prove that $\nabla_{ E+\epsilon E'}V_{\epsilon}$ tends to zero  as $\epsilon$ tends to zero. For this, note that $$\nabla_{ E+\epsilon E'}V_{\epsilon}= n L_{\epsilon}^{n-1}\cdot E + \epsilon n L_{\epsilon}^{n-1} \cdot E',$$ and $$L_{\epsilon}^{n-1}\cdot E = \pi^*(-K_X)^{n-1}\cdot E + O(\epsilon),$$ where by the projection formula $\pi^*(-K_X)^{n-1}\cdot E$ vanishes. The theorem is thus proven.\end{proof}

\begin{remark} \label{rmk:alpha-vs-delta}
The condition in the statement of Theorem \ref{thm:bodymainthm} involves both knowledge of the delta invariant of $X$ and the alpha invariant of $X$. A weaker result only involving $\delta(X)$ can be obtained using the bound $\alpha(X) \geq \frac{1}{n+1}\delta(X)$, which implies the hypothesis of Theorem \ref{thm:bodymainthm} can be replaced with the hypothesis $$\delta(X) \frac{V_{\epsilon}}{V_0}-1>\frac{n+1}{V_0}\nabla_{E+\epsilon E'}V_{\epsilon}.$$
\end{remark}

\subsection{Calabi--Yau and general type varieties} Similar arguments to the Fano case apply also to Calabi--Yau and general type settings, using the simplified expression for the beta invariant in this setting explained in Example \ref{ex:fanocygt}. As the proofs are a  simpler version of that in the Fano case, we merely sketch the arguments. 

By definition, for $X$ to be Calabi--Yau we mean that $K_X$ is numerically trivial. We fix an ample line bundle $L$ on $X$, so that the beta invariant takes the form $$\beta_{L}(\mu) = \int A_X d\mu.$$ We assume that $X$ has klt singularities and take a birational morphism $\pi: Y \to X$ from a normal projective variety $Y$, such that the discrepancies are non-positive. Note that if $\pi$ is crepant, then $Y$ is numerically Calabi--Yau and hence automatically uniformly K-stable with respect to any polarisation. As such, for our result to have any interest, one should assume that the discrepancies of $\pi$ are further nontrivial. Write $$K_Y -\pi^*K_X = -E,$$ and let $E'$ be an effective $\Q$-divisor such that $-E'$ is $\pi$-ample. Numerically, $K_Y$ and $-E$ agree. We set $L_{\epsilon}=\pi^*L-\epsilon E'$, assumed ample, $V_{\epsilon} = \vol(L_{\epsilon})$, $V_0 = \vol(L)$ and assume that $E+\epsilon E'$ is a sum of prime, $\Q$-Cartier divisors, as in the Fano setup.

\begin{theorem}\label{CY}
With all notation as above, suppose that 
 $$V_{\epsilon}\alpha(X,L)>\nabla_E V_{\epsilon}.$$
Then $(Y,L_{\epsilon})$ is uniformly K-stable.
\end{theorem}

One can replace the  hypothesis of the theorem with a delta invariant hypothesis, as in Remark \ref{rmk:alpha-vs-delta}, using $\alpha(X,L) \geq \frac{1}{n+1}\delta(X,L)$.

\begin{proof} In comparison with the Fano case, the main difference is that our polarisation $L$ is no longer the (anti)-canonical class when $\epsilon=0$, so homogeneity does not play the same role. Furthermore, the natural log Calabi--Yau pair is $(Y,E;L_{\epsilon})$, whose beta invariant is simply given by $$\beta_{(Y,E;L_{\epsilon})}(\mu) = \int A_X d\mu.$$ Arguing much as before we see, since $K_X$ is numerically trivial

\begin{align*}\beta_{(Y,L_{\epsilon})}(\mu) &= \int A_X d\mu -\left(\nabla_E \|\mu\|_{L_{\epsilon}} - \int \phi_E d\mu\right), \\ &\geq \left(1 - \frac{\nabla_E V_{\epsilon}}{V_{\epsilon}\alpha(X,L)} \right)\int A_X d\mu, \\ &\geq \left(1 - \frac{\nabla_E V_{\epsilon}}{V_{\epsilon}\alpha(X,L)} \right)\left(\delta(X,L)\frac{V_{\epsilon}}{V_0}\right)\|\mu\|_{L_{\epsilon}},
\end{align*} which proves the result.
\end{proof}

Applying the argument to the case when $K_X$ is ample, so that $X$ is of general type, requires a further hypothesis, as there is an unfavourable sign in the argument. The beta invariant in this setting is given by $$\beta_{K_X}(\mu) = \int A_X d\mu + \|\mu\|_{K_X},$$ and we retain our assumption that $X$ is klt, so that $(X,K_X)$ is uniformly K-stable. We again write $$K_Y -\pi^*K_X = -E,$$ for $E$ an effective $\Q$-divisor and fix an effective $\Q$-divisor $E'$ such that $-E'$ is $\pi$-ample, and let $L_{\epsilon} = \pi^*K_X - \epsilon E'$. In this situation, the natural log pair to consider is $(Y,E-\epsilon E';L_{\epsilon})$, and we must therefore assume that $E-\epsilon E'$ is an effective sum of prime $\Q$-Cartier divisors. With this setup, we obtain the following.

\begin{theorem}\label{GT}
Suppose that
\begin{enumerate}[(i)]
\item the $\R$-divisor $E-\epsilon E'$ is an effective sum of prime $\R$-Cartier divisors;
\item $\alpha(X,K_X) \geq \frac{\nabla_{E-\epsilon E'}V_{\epsilon}}{V_{\epsilon}}.$
\end{enumerate}
Then $(Y,L_{\epsilon})$ is uniformly K-stable.
\end{theorem}

Note that $\alpha(X,K_X)>0$ by hypothesis that $X$ is klt, while $\nabla_{E-\epsilon E'}V_{\epsilon}$ tends to zero as $\epsilon$ tends to $0$. As such, the second hypothesis is automatic for $0<\epsilon\ll 1$. The first hypothesis is satisfied, for example, for surfaces with $\frac 1r(1,1)$-singularities, taking $E=E'$, provided $r >2$ \cite[Example 1.5.2]{CD}. Its necessity in our arguments is to ensure Proposition \ref{S-difference-lowerbound} is applicable. 

\subsection{Example} Consider a degree three del Pezzo surface $X$ with a single $A_1$-singularity; our main reference for such surfaces is Bruce--Wall \cite{BrWa}. Such singular cubic surfaces admit three-dimensional moduli, and one explicit choice is given by $$V\left(x_3\left(x_0^2+x_1^2+x_2^2\right)+x_0^3+x_1^3+x_2^3\right) \subset \pr^3.$$ In this example, the unique singular point is $[0:0:0:  1]$, which is locally analytically of the form $x_0^2+x_1^2+x_2^2=0$ (or the singular point of $\C^2/(\Z/2\Z)$ under the involution $(x,y) \to (-x,-y)$), which is thus an $A_1$-singularity. 

A crepant resolution $\pi: Y \to X$ is given by blowing up the unique singular point. We may take $E'$ to be the exceptional divisor, which is the unique $(-2)$-curve in $Y$. We firstly claim that $$L_{\epsilon} = \pi^*(-K_X) - \epsilon E'$$ is ample provided $0<\epsilon<1.$ Indeed, the effective cone of $Y$ is generated by $(-1)$-curves along with $E'$, and a standard Hodge index theorem argument gives the bound $E'\cdot C \leq 1$ for $C$ a $(-1)$-curve \cite[Lemma 2.13]{CJ}. The Nakai--Moishezon theorem then implies the ampleness claim. 

The delta invariant of $X$ is given by $\delta(X) = \frac{6}{5}$ \cite{DenisovaDP3}, while the alpha invariant of $X$ is given by $\alpha(X)=\frac{2}{3}$ \cite{Cheltsov09}. The volume of $L_{\epsilon}$ is trivially calculated to be $V_{\epsilon} = 3 - 2\epsilon^2$, and $\nabla_{E'}V_{\epsilon} = 4\epsilon$. As such, Theorem \ref{thm:bodymainthm} applies, and we obtain:

\begin{corollary}
With all notation as above, $(Y,L_{\epsilon})$ is uniformly K-stable provided $$0<\epsilon<\frac{1}{4}.$$ In particular, $(Y,L_{\epsilon})$ admits cscK metrics for $\epsilon$ within this region.
\end{corollary}


\vspace{4mm}

\begin{thebibliography}{99}

\bibitem{calabi-book}
C. Araujo, A.-M. Castravet, I. Cheltsov, K. Fujita, A.-S. Kaloghiros, J. Martinez-Garcia, C. Shramov, H. S\"u{\ss}, N. Viswanathan, \emph{The Calabi problem for Fano threefolds.} London Math. Soc. Lecture Note Ser., 485 Cambridge University Press, Cambridge, 2023. vii+441pp.

\bibitem{AP}
C. Arezzo and F. Pacard, \emph{Blowing up and desingularizing constant scalar curvature Kähler manifolds.} Acta Math. 196 (2006), no. 2, 179–228.

\bibitem{BlumJonsson20}
H. Blum, M. Jonsson,  \emph{Thresholds, valuations, and {K}-stability}. Advances in Mathematics 365 (2020), 107062.

\bibitem{BX}
H. Blum and C. Xu, \emph{Uniqueness of K-polystable degenerations of Fano varieties.} Ann. of Math. (2) 190 (2019), no. 2, 609–656.
 
\bibitem{BFJ}
S. Boucksom, C. Favre and M. Jonsson,  \emph{Differentiability of volumes of divisors and a problem of {T}eissier}. Journal of Algebraic Geometry, 2009, 18 (2), pp. 279-308.

\bibitem{BHJ}
S. Boucksom, T. Hisamoto and M. Jonsson, \emph{Uniform {K}-stability, {D}uistermaat-{H}eckman measures and
              singularities of pairs}. Ann. Inst. Fourier (Grenoble) 67 (2017), no. 2, 743--841.

\bibitem{BJ}
S. Boucksom and M. Jonsson, \emph{On the Yau-Tian-Donaldson conjecture for weighted cscK metrics}. (2025) arXiv:2509.15016, 84pp.

\bibitem{BJglobal}
S. Boucksom and M. Jonsson, \emph{Global pluripotential theory over a trivially valued field.} Ann. Fac. Sci. Toulouse Math. (6) 31 (2022), no. 3, 647–836.

\bibitem{BJ23}
S. Boucksom and M. Jonsson, \emph{A non-Archimedean approach to K-stability, II: divisorial stability and openness.} Journal f\"ur die reine und angewandte Mathematik (Crelles Journal), vol. 2023, no. 805, 2023, pp. 1-53. 

\bibitem{BJT}
S. Boucksom, M. Jonsson and A. Trusiani, \emph{Weighted extremal K\"ahler metrics on resolutions of singularities.} Comm. Pure Appl. Math. 79 (2026), no. 4, 1073–1148.

\bibitem{BrWa}
J. W. Bruce and C. T. C. Wall, \emph{On the classification of cubic surfaces.} J. London Math. Soc. (2) 19 (1979), no. 2, 245–256.

\bibitem{CJ}
P. Cao and C. Jiang, \emph{Torsion exceptional sheaves on weak del Pezzo surfaces of type A.}
J. Algebra 499 (2018), 583–609.

\bibitem{Cheltsov09}
I. Cheltsov, \emph{On singular cubic surfaces}. Asian Journal of Mathematics, 13 (2), 2009, 191–214.

\bibitem{CC}
X. Chen and J. Cheng, \emph{On the constant scalar curvature K\"ahler metrics (II)—Existence results.}
J. Amer. Math. Soc. 34 (2021), no. 4, 937–1009.

\bibitem{CDS}
X. Chen, S. Donaldson and S. Sun, \emph{K\"ahler-{E}instein metrics on {F}ano manifolds. {I, II, III}}. J. Amer. Math. Soc. 28 (2015), 183-197, 199-234, 235-278.

\bibitem{CD}
M. Chitayat and A. Dubouloz, \emph{The rigid Pham-Brieskorn threefolds.} Adv. Math. 482 (2025), part C, Paper No. 110640, 33pp.

\bibitem{DZ}
T. Darvas and K. Zhang, \emph{A YTD correspondence for constant scalar curvature metrics}. (2025) arXiv:2509.15173, 52pp.

\bibitem{DenisovaDP3}
E. Denisova, \emph{$\delta$-invariants of Du Val del Pezzo surfaces of degree 3}. (2023) arXiv:2311.14181, 36pp.

\bibitem{RDalpha}
R. Dervan, \emph{Alpha invariants and K-stability for general polarizations of Fano varieties.} Int. Math. Res. Not. IMRN 2015, no. 16, 7162–7189.

\bibitem{RDuniform}
R. Dervan, \emph{Uniform stability of twisted constant scalar curvature K\"hler metrics.} Int. Math. Res. Not. IMRN 2015, no. 16, 7162–7189.

\bibitem{RDmabuchi}
R. Dervan, \emph{Alpha invariants and coercivity of the Mabuchi functional on Fano manifolds.} Ann. Fac. Sci. Toulouse Math. (6) 25 (2016), no. 4, 919–934.

\bibitem{RDgeneral}
R. Dervan, \emph{The constant scalar curvature Kähler condition is very general}. (2025)	arXiv:2504.15195, 18pp.

\bibitem{DL}
R. Dervan and E. Legendre, \emph{Valuative stability of polarised varieties.} Math. Ann. 385 (2023), no. 1-2, 357–391.

\bibitem{DervanReboulet26}
R. Dervan and R. Reboulet, \emph{A birational version of K-stability for big classes}. (2026)	arXiv:2603.25605, 40pp.

\bibitem{DS} R. Dervan and L. M. Sektnan, \emph{Extremal K\"ahler metrics on blowups}. (2021)	arXiv:2110.13579, 41pp.

\bibitem{SKD}
S. K. Donaldson, \emph{Constant scalar curvature metrics on toric surfaces.} Geom. Funct. Anal. 19 (2009), no. 1, 83–136.

\bibitem{KFvaluative}
K. Fujita, \emph{A valuative criterion for uniform K-stability of $\Q$-Fano varieties.} J. Reine Angew. Math. 751 (2019), 309–338.

\bibitem{KFopen}
K. Fujita, \emph{Openness results for uniform K-stability.} Math. Ann. 373 (2019), no. 3-4, 1529–1548.

\bibitem{FO}
K. Fujita and Y. Odaka, \emph{On the K-stability of Fano varieties and anticanonical divisors.} Tohoku Math. J. (2) 70 (2018), no. 4, 511–521.

\bibitem{IS}
N. Ilten and H. S\"u{\ss}, \emph{K-stability for Fano manifolds with torus action of complexity 1.} Duke Math. J. 166 (2017), no. 1, 177–204.

\bibitem{KM}
J. Koll\'ar and S. Mori, \emph{Birational geometry of algebraic varieties.} Cambridge Tracts in Math., 134
Cambridge University Press, Cambridge, 1998, viii+254pp.

\bibitem{RL1}
R. Lazarsfeld, \emph{Positivity in algebraic geometry. I}.
Ergeb. Math. Grenzgeb. (3), 48 Springer-Verlag, Berlin, 2004, xviii+387pp.

\bibitem{RL2}
R. Lazarsfeld, \emph{Positivity in algebraic geometry. II}.
Ergeb. Math. Grenzgeb. (3), 49 Springer-Verlag, Berlin, 2004, xviii+385pp.

\bibitem{LM}
R. Lazarsfeld and M. Musta\c{t}\u{a}, \emph{Convex bodies associated to linear series.} Ann. Sci. \'Ec. Norm. Sup\'er. (4) 42 (2009), no. 5, 783–835.

\bibitem{CL}
C. Li, \emph{K-semistability is equivariant volume minimization.} Duke Math. J. 166 (2017), no. 16, 3147–3218.

\bibitem{CL3}
C. Li, \emph{Geodesic rays and stability in the cscK problem.} Ann. Sci. \'Ec. Norm. Sup\'er. (4) 55 (2022), no. 6, 1529–1574.

\bibitem{CL2}
C. Li, \emph{Non-Archimedean methods for canonical K\"ahler metrics.} (2023) Minicourse given in Le Croisic.


\bibitem{LXZ}
Y. Liu, C. Xu and Z. Zhuang, \emph{Finite generation for valuations computing stability thresholds and applications to K-stability.} Ann. of Math. (2) 196 (2022), no. 2, 507–566.

\bibitem{MPWN}
P. Mesquita-Piccione and D. Witt Nystr\"om, \emph{A transcendental non-Archimedean Calabi--Yau Theorem with applications to the cscK problem.} (2025)  	arXiv:2509.09442, 42pp.

\bibitem{YO}
Y. Odaka, \emph{The GIT stability of polarized varieties via discrepancy.} Ann. of Math. (2) 177 (2013), no. 2, 645–661.

\bibitem{OS} 
Y. Odaka and S. Sun, \emph{Testing log K-stability by blowing up formalism.} Ann. Fac. Sci. Toulouse Math. (6) 24 (2015), no. 3, 505–522.

\bibitem{RW}
R. Reboulet and Y. Wu, \emph{Quasimonomial Monge--Amp\`ere equations for big classes.} (2026)  	arXiv:2611.24589, 35pp.

\bibitem{SS}
R. Seyyedali and G. Sz\'ekelyhidi, \emph{Extremal metrics on blowups along submanifolds.} J. Differential Geom. 114 (2020), no. 1, 171–192.

\bibitem{ZSD}
Z. Sj\"ostr\"om Dyrefelt \emph{CscK metrics on birational models of projective varieties.} (2026) 	arXiv:2608.03572, 30pp.

\bibitem{JS}
J. Stoppa, \emph{Unstable blowups.} J. Algebraic Geom. 19 (2010), no. 1, 1–17.

\bibitem{GS}
G. Sz\'ekelyhidi,  \emph{Blowing up extremal K\"ahler manifolds II}. Invent. Math. 200 (2015), no. 3, 925–977.

\bibitem{Trusiani23}
A. Trusiani, \emph{A relative Yau-Tian-Donaldson conjecture and stability thresholds.} Adv. Math. 441 (2024), Paper No. 109537, 95pp.

\bibitem{AT}
A. Trusiani, \emph{A solution to the Yau-Tian-Donaldson conjecture through special Fujita approximations.} (2026) 	arXiv:2605.30063, 25pp.

\bibitem{BW}
B. Wang, \emph{Ricci flow on Orbifold.} (2010)  	arXiv:1003.0151, 47pp.

\bibitem{wang-zhou-toric}
X.-J. Wang and B. Zhou, \emph{On the existence and nonexistence of extremal metrics on toric K\"ahler surfaces.} Adv. Math. 226 (2011), no. 5, 4429–4455.

\bibitem{DWN}
D. Witt Nystr\"om, \emph{Two {Calabi}-{Yau} theorems for degenerations of compact {K{\"a}hler} manifolds}, Proc. ICM (2026).


\bibitem{xu-book}
C. Xu, \emph{K-stability of Fano varieties.} New Math. Monogr., 50
Cambridge University Press, Cambridge, 2025. xi+411pp.
\end{thebibliography}
\end{document}